\documentclass[12pt]{amsart}
\usepackage[T1]{fontenc}
\usepackage{lmodern}
\usepackage{amsmath,amssymb,amsthm}
\usepackage[margin=1in]{geometry}
\usepackage{microtype}
\usepackage[colorlinks=true, urlcolor=blue]{hyperref}
\usepackage{enumitem,xcolor}
\hypersetup{hidelinks}
\newcommand{\SG}{\mathcal{SG}}

\newtheorem{theorem}{Theorem}[section]
\newtheorem{lemma}[theorem]{Lemma}
\newtheorem{proposition}[theorem]{Proposition}

\theoremstyle{definition}

\newtheorem{example}[theorem]{Example}
\theoremstyle{remark}

\numberwithin{equation}{section}

\usepackage{tikz}
\usepackage{tikz-cd}

\begin{document}
\title{4-manifold topology: amenable groups}
\author{Vyacheslav Krushkal}
\address{Department of Mathematics, University of Virginia, Charlottesville, VA 22904}
\email{krushkal\char 64 virginia.edu}
\begin{abstract}
We show that the topological disk embedding theorem holds for $4$-manifolds with amenable fundamental group. As a consequence of the proof method, an effective criterion is formulated for solving specific disk embedding problems for any fundamental group.
\end{abstract}
\maketitle

\section{Introduction}
The disk embedding theorem for {\em good groups} is a result that enables application of methods of higher-dimensional topology -- the $s$-cobordism theorem \cite{Smale} and surgery theory \cite{Browder, Novikov, Sullivan, Wall} -- to $4$-manifolds in the topological category. In more detail, the DET is used when the Whitney trick has to be applied to make certain disks or $2$-spheres disjoint, in the presence of algebraically dual spheres. 

The disk embedding theorem in the simply-connected case was proved by Freedman in his foundational work \cite{F0}. Groups for which the disk embedding theorem holds are called {\em good}. Elementary amenable groups were shown to be good in \cite{F1}; the class of good groups was later extended to include subexponentially amenable groups $\SG$ in \cite{FT,KQ}. Here subexponentially amenable groups are defined as the smallest class of groups that contains all finitely generated groups of subexponential growth and is closed under extensions, direct limits, subgroups, and quotients. More recently, the author showed in \cite{K26} that groups of finite collision rank are good, providing first examples of good groups outside the class $\SG$. All known good groups to date are contained in the class of amenable groups. The main result of this paper is the following theorem.

\begin{theorem} \label{thm: main}
Amenable groups are good.
\end{theorem}

Freedman conjectured that nonabelian free groups are not good \cite{F1}. A proposed proof, pending verification, that nonabelian free groups are not good has recently been announced by OpenAI \cite{OAI}. As a consequence of Theorem \ref{thm: main} and assuming that the obstruction proof for groups containing non-abelian free groups is correct, it is reasonable to conjecture that the class of good groups coincides with amenable groups.

Theorem \ref{thm: main} follows from the proof of the $\pi_1$-null disk lemma for amenable groups; see \cite{FQ, BKKPR, PRT} for a detailed discussion of the disk embedding theorem and of the $\pi_1$-null disk lemma. Our proof crucially relies on and builds on the method of the proof that subexponential groups are good in \cite{KQ}. 

As a consequence of the method of the proof of Theorem \ref{thm: main}, in Section \ref{sec: certificate} we formulate a criterion for a given capped grope and {\em any} fundamental group. The criterion guarantees the existence of a ${\pi}_1$ null disk. Surprisingly, there are examples of capped gropes whose double point loop set includes {\em generators} of a group containing a nonabelian free group (so the disk embedding theorem in general is obstructed according to the proposed proof \cite{OAI}), yet the construction produces a $\pi_1$ null disk for the given data. Interesting examples are given in free groups as well.

{\bf Acknowledgements.} I would like to thank Mike Freedman for numerous discussions over the years. The proof in this paper crucially relies on the methods developed in \cite{KQ}; I would like to thank Frank Quinn for sharing his insight and for many discussions of these techniques. 

This work was supported in part by NSF grant DMS-2405044, Renaissance Philanthropy’s AI for Math Seed Grant, and by Logical Intelligence.

{\bf AI disclosure.} The proof of the main result of this paper was motivated by the analysis and attempts to extend my recent results \cite{K26} on collision rank. In my work on the disk embedding theorem I considered an approach using choices of free caps after splitting in \cite{KQ}, both before AI tools were available and more recently in discussions with LLM models; the key dichotomy between a choice of free caps and the existence of a $\pi_1$-null path -- Proposition \ref{prop:dichotomy} -- was proposed by ChatGPT in November 2026. Additionally, examples of specific problems with positive certificates, for any fundamental group, were developed with the assistance of ChatGPT.

\section{Proof of Theorem \ref{thm: amenable}}

\begin{theorem} \label{thm: amenable}
Let $(G,\gamma)$ be a capped grope with $m\geq 3$ caps per dyadic branch, and $\rho\colon {\pi}_1(G)\to \pi$ a group homomorphism to an amenable group $\pi$.  Then $\gamma$ bounds a map of a disk into $G$ whose double point loops are trivial in $\pi$.
\end{theorem}

\begin{proof}
Let $S$ denote a finite subset of $\pi$ determined by the double point loops of $G$. Let $A$ be a (finite) F\o lner subset $A\subset \pi$ such that for any $s\in S$, 
\begin{equation} \label{eq: Folner}
\left| A_s \right|>\frac{2\left| A \right|}{m}, \; \, {\rm where} \; \, A_s:= A\cap As^{-1}.
\end{equation}

For the remainder of the proof, set $N:=\left| A \right|$. Following the terminology and the proof of \cite{KQ}, split the capped grope $G$ to distance $N$, eliminating collisions through distance $N$ as in \cite[\S2.6]{KQ}; abusing the notation, we continue denoting the result by $G$. The basic idea (inductive step) in a grope splitting is illustrated in Figure \ref{fig:split}, see \cite{K}. The proof method in \cite{KQ} is based on an elaborate iterative application of this step, achieving uniformity of group elements and dyadic labels in intersections through distance $N$. 

\begin{figure}[ht]
\centering
\includegraphics[height=5cm]{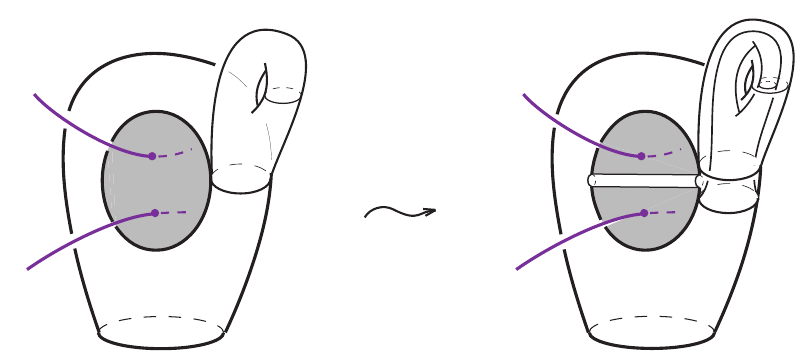}
\caption{Grope splitting: intersections carrying different group elements or different dyadic labels are separated into different caps.}
\label{fig:split}
\end{figure}

Consider the graph $\Gamma$ determined of the intersections of $G$, defined as follows. The vertices are branches of $G$, and edges correspond to intersections of caps. Each branch $B$ has $m$ caps, and the caps will be denoted $(B,i)$ where $i$ is one of $m$ indices. (The proof in \cite{KQ} uses {\em dyadic labels} which are not needed in the argument here.) The edge corresponding to an intersection between $(B,i)$ and $(C,j)$ has its ends labeled by these caps and denoted $(B,i) \overset{s}{\rightarrow} (C,j)$. Here an orientation of the edge (or equivalently the order of the two caps) is chosen, then $s\in \pi$ denote the group element corresponding to the intersection. Reversing the arrow gives $s^{-1}$.

\begin{proposition} \label{prop:dichotomy}
Let $A\subseteq\pi$ be finite, with $N=|A|>0$. Suppose that for each edge label $s$,
\[
    |A_s|>\frac{2N}{m}, \; \,  A_s=A\cap As^{-1}.
\]
Then at least one of the following holds.
\begin{enumerate}[label=\textup{(\roman*)},leftmargin=2em,nosep,itemsep=3pt]
\item There is a nonempty admissible path of length at most $N$ with product $1$.
\item One can choose one cap per branch so that no edge has both ends chosen.
\end{enumerate}
\end{proposition}

Here a path is {\em admissible} if it enters and exits each branch through distinct caps. It may revisit vertices and reuse edges.
For amenable $\pi$, such an $A$ exists by the F{\o}lner criterion, as explained above. Despite the apparent simplicity of the proposition, it is worth noting that the structure of the intersection graph is quite complicated; indeed, the complexity of the splitting method in \cite{KQ} is double exponential.

\begin{figure}[ht]
\centering
\begingroup
\setlength{\unitlength}{1cm}
\begin{picture}(15.176,4.5)
  \put(0,0){\includegraphics[height=4.5cm]{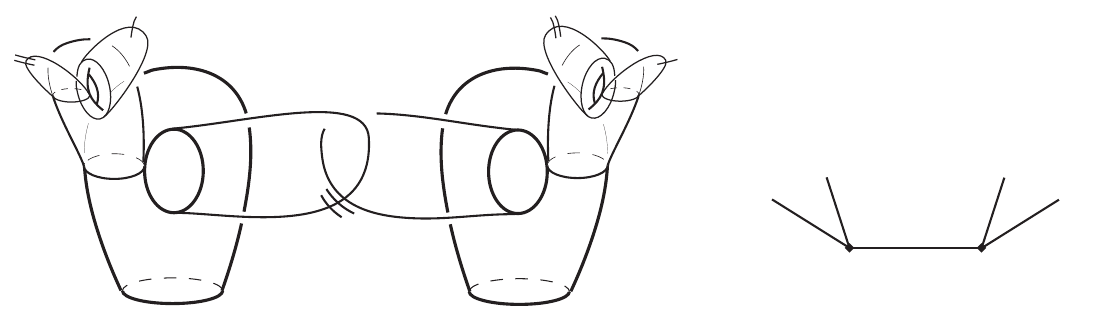}}
  \put(0.25,4.00){\makebox(0,0){\small $g_1$}}
  \put(2.15,4.23){\makebox(0,0){\small $g_2$}}
  \put(4.63,1.05){\makebox(0,0){\small $g_3$}}
  \put(7.25,4.23){\makebox(0,0){\small $g_4$}}
  \put(9.37,4.00){\makebox(0,0){\small $g_5$}}
  \put(10.94,1.23){\makebox(0,0){\small $g_1$}}
  \put(11.80,1.82){\makebox(0,0){\small $g_2$}}
  \put(12.64,0.72){\makebox(0,0){\small $g_3$}}
  \put(13.40,1.82){\makebox(0,0){\small $g_4$}}
  \put(14.49,1.23){\makebox(0,0){\small $g_5$}}
\end{picture}
\endgroup
\caption{The graph encoding cap-cap intersections of the split grope. (Each intersection point gives rise to an edge; only a single edge is shown in the figure.)}
\label{fig:tree}
\end{figure}

{\em Proof of Proposition \ref{prop:dichotomy}.}
Suppose (i) fails, i.e. there is no nonempty admissible path of length at most $N$ with product $1$. A key idea is to consider the part of the cover induced by $\pi_1 G^c\to \pi$ determined by $A$. In more detail, define the graph $\Gamma_A$ with one copy $B_g$ of each branch $B$
for each $g\in A$, retaining the cap labels. For each edge of $\Gamma$ include the copies
\[
   (B,i)\xrightarrow{\,s\,}(C,j)
   \quad\longmapsto\quad
   (B_g,i)\xrightarrow{\,s\,}(C_{gs},j)
   \qquad(g\in A_s).
\]
An admissible path of $N$ steps in $\Gamma_A$ would have $N+1$ successive subscripts (group elements
in $A$), so two of them would agree. If the intermediate labels have product $h$ and the
repeated group element is $g$, then $gh=g$, so $h=1$. Forgetting subscripts gives
a path as in (i), since the cap labels are unchanged.

The following procedure picks a {\em distinguished cap} for each branch.
At each vertex $v$ of $\Gamma_A$, choose a longest admissible path starting at $v$.
Denote by $h(v)$ its length and pick its first exit cap, i.e. the cap through which the path leaves the branch. (If $v$ is isolated, pick any of its caps.)

{\em Claim: every edge of $\Gamma_A$ has a distinguished end.}
Indeed, let its endpoints be $v,w$ with $h(v)\ge h(w)$. If its end at $v$ were not distinguished, we could traverse the edge from $w$ to $v$ and then follow the chosen
walk from $v$. We would enter through an undistinguished cap and leave through the distinguished
one, giving an admissible path of length $1+h(v)>h(w)$, a contradiction.

Let $D(B,i)=\{g\in A:{\rm cap }i\text{ is distinguished at }B_g\}$.
Fix an edge $(B,i)\xrightarrow{\,s\,}(C,j)$ of $\Gamma$. For each $g\in A_s$, its
copy has a distinguished end, so $g\in D(B,i)$ or $gs\in D(C,j)$. Distinct $g$ give
distinct $gs$, so
\[
   |D(B,i)|+|D(C,j)|\ \ge\ |A_s|\ >\ \frac{2N}{m}.
\]
At each branch $B$, exactly one distinguished cap gives $\sum_{i=1}^m |D(B,i)|=N$.
Choose a cap of least count, at most $N/m$. If both ends of an edge were chosen,
their counts would sum to at most $2N/m$, contradicting the inequality above.
This proves (ii).

This concludes the proof of Proposition \ref{prop:dichotomy}.

The Proposition gives a proof of Theorem \ref{thm: amenable} as follows. In (i), totally contract the first branch across its exit cap. Push down and back up along all realizations of the prescribed dyadic pattern \cite[\S4.2]{KQ}, then push the resulting $\pi_1$-null intersections down to the base. The uniform structure of the split grope is left intact after this step. Continue as long as option (i) exists as an outcome of the proposition. If there are no such admissible paths, use (ii) to surger the base surface along the disjoint caps. This last step is implemented smoothly, but generally there are $\pi_1$-null self-interesections of the base surface as a result of applications of (i). 
\end{proof}

\section{A criterion for $\pi_1$-null problems for any group} \label{sec: certificate} 

The setup here is analogous to the context of Proposition \ref{prop:dichotomy} but with a key difference that there is no restriction of the fundamental group $\pi$. In both examples below, $\pi$ contains a free nonabelian subgroup; according to the proposed proof \cite{OAI}, the disk embedding theorem in general fails for these groups.

\begin{lemma} \label{lem: criterion} Let $(G^c,\gamma)$ be a capped grope with $m\geq 3$ caps per dyadic branch in a $4$-manifold $M$, and set $\pi:=\pi_1M$. Consider the symmetric set of double point elements $S\subseteq\pi$.
Suppose a nonempty finite set $A\subseteq\pi$
satisfies
\begin{equation} \label{eq: Folner1}
    |A\cap As^{-1}|
       \ >\ \frac{2}{m}|A|
\end{equation}
for each $s\in S$.
Then $\gamma$ bounds an immersed disk in $G^c$ with all double point loops trivial in $\pi_1(M)$.
\end{lemma}

The proof is analogous to the proof of Proposition \ref{prop:dichotomy}, except that the overlap \eqref{eq: Folner1} is an assumption rather than a consequence of the group structure.

\begin{example}
Consider $\pi$ equal to the free product of two cyclic groups of order $3$, 
\[\pi=C_3*C_3=\langle a,b\mid a^3=b^3=1\rangle. \]
Let $S, A$ be the subsets
\[
          S:=\{a^{\pm1},b^{\pm1}\},\qquad A=S\cup\{1\}.
\]
Since right multiplication by $a$ permutes $1,a,a^2$ (and the analogous statement about $b$), one checks that the overlap \eqref{eq: Folner1} equals 
$3/5>1/2$. A $4$-manifold $M$ with fundamental group $\pi$ and a capped grope $G$ with the prescribed double point set $S$ can be constructed as follows. The capped grope of height $2$ where each body stage has genus $1$, the caps are disjoint, and each cap has a single self-intersection point, is the standard $4$-dimensional $1$-handlebody $\natural^4(S^1\times D^3)$. Denoting the standard generators of its free fundamental group by $a,b,c,d$, attach $2$-handles identifying $c$ with $a^{-1}$ and $d$ with $b^{-1}$; $M$ is obtained by additionally attaching two $2$-handles to implement the cyclic relations in $\pi$.  Note that the elements $ab,a^{-1}b^{-1}$ freely generate a subgroup of rank two.
\end{example}

\begin{example}
In the free group of rank two, $F_{x,y}$, consider $A, S$  both to be the ball of radius $2$ centered at the identity element of $F_{x,y}$;  their size is $17$. Inversion identifies $A_s$ with the intersection of the radius-two balls about $1$ and $s$. The overlap  test works for a dyadic height three grope (at least $7$ caps are needed per branch) since the minimum overlap is  $5/17>2/7$. 
\end{example}

\end{document}